\documentclass[reqno,11pt]{amsart}
\usepackage[letterpaper,hmargin=1.25in,vmargin=0.9in]{geometry}
\usepackage[T1]{fontenc}
\usepackage{lmodern}
\usepackage{microtype}
\usepackage{mathtools,amssymb}
\usepackage[unicode,hidelinks]{hyperref}
\allowdisplaybreaks[1]
\newcommand{\R}{\mathbb{R}}
\newcommand{\doi}[1]{DOI: \href{https://doi.org/#1}{\nolinkurl{#1}}}

\theoremstyle{plain}
\newtheorem*{theorem}{Theorem}
\newtheorem*{lemma}{Lemma}
\theoremstyle{remark}
\newtheorem*{remark}{Remark}

\title[Lower bound for the translative covering density of a simplex]{Lower bound for the translative covering density of a simplex}
\author{Jun Wang}
\address{School of Mathematical Sciences \& Institute of Mathematics and Interdisciplinary Sciences, Tianjin Normal University, Tianjin 300387, China}
\email{junwang@tjnu.edu.cn}
\thanks{Jun Wang is supported by Tianjin Natural Science Foundation Project (26JCQNJC00240).}

\author{Fei Xue}
\address{School of Mathematical Sciences, Nanjing Normal University, Nanjing 210046, China}
\email{05429@njnu.edu.cn}
\date{}
\hypersetup{
  pdftitle={Lower bound for the translative covering density of a simplex},
  pdfauthor={Jun Wang and Fei Xue},
  pdfsubject={Discrete geometry},
  pdfkeywords={Simplex, translative covering, covering density}
}

\begin{document}
\begin{abstract}
We prove that the translative covering density of an $n$-simplex is at least $(n+1)(n/(n+1))^n$. To our knowledge, this is the first lower bound that tends to infinity with $n$. In particular, we give a lower bound $27/16$ for the translative covering density of a tetrahedron. The proof uses strips parallel to the facets of a reflected simplex.
\end{abstract}
\maketitle

\section{Introduction}\label{sec:introduction}

Let $K$ be an $n$-dimensional convex body in $\mathbb{R}^{n}$, i.e.~a compact and convex set with non-empty interior. For a measurable subset $S \subseteq \mathbb{R}^n$, we denote by $V(S)$ its volume, that is, its Lebesgue measure. A set $X\subseteq\R^n$ is locally finite if every bounded set contains only finitely many points of $X$. For a locally finite point set~$X$, we call $\mathcal C= \{K+\mathbf{x}:\mathbf{x}\in X\}$ a covering of space by translates of~$K$, if $\bigcup_{\mathbf{x}\in X}(K+\mathbf{x})=\mathbb{R}^{n}$.
Writing $W_\ell=[-\ell,\ell]^n$ for the $n$-dimensional cube, we define the density of such a covering $\mathcal C$ by
$$\theta(\mathcal C)=\limsup_{\ell\to\infty}\frac{\#(X\cap W_\ell)\,V(K)}{V(W_\ell)}.$$
Then, the translative covering density of $K$ is defined as $\theta_{T}(K)=\inf\limits_{\mathcal C} \theta(\mathcal C)$, where the infimum ranges over all coverings $\mathcal C$ by translates of~$K$. Let $\Lambda$ be a full-rank lattice in $\mathbb{R}^{n}$ with determinant $\det(\Lambda)$. It is clear that $\Lambda$ is a discrete additive subgroup of $\mathbb{R}^n$. Restricting $X$ to full-rank lattices gives the lattice covering density $\theta_L(K)$. Clearly, we have
$$1\le\theta_T(K)\le\theta_L(K)<\infty.$$
For more information on covering densities, we refer to~\cite{Fej23,Goo17}.

Many famous mathematicians contribute a lot to the study of the problem of packing a given convex body such as an $n$-simplex into $\mathbb{R}^n$. Early in ancient Greece, Aristotle made a mistake claiming that congruent regular tetrahedra can fill the whole space. In 1900, Hilbert~\cite{Hil} listed the problem how to arrange congruent regular tetrahedra most densely in space in the third part of his 18th problem. For more mysteries in packing regular tetrahedra, see Lagarias and Zong~\cite{Lag}. Covering is usually thought of as a counterpart of packing. Determining or at least estimating the (lattice) covering density of a convex body is a classical problem in the Geometry of Numbers and continues to receive interest in the community.

Here, we mainly study the translative covering density of an $n$-simplex $S_{n}$.

For a triangle $S_{2}$, in 1950, F\'ary~\cite{Far} proved that $\theta_L(S_{2})=3/2$. Januszewski~\cite{Jan} established $\theta_T(S_{2})=\theta_L(S_{2})=3/2$ in 2010. However, it is still an open problem whether $\theta_T(K)=\theta_L(K)$ holds or not for every two-dimensional convex domain $K$. In 2022, Ambrus~\cite[Problem~3]{AW} asked whether Januszewski's theorem admits a simpler proof and whether it extends to higher-dimensional simplices. Inspired by the work of Ambrus~\cite{AW,Am}, we further study the covering densities of all $n$-simplices.

For a tetrahedron $S_{3}$, Li, Fu and Zhang~\cite{LFZ} proved that $\theta_T(S_{3})\ge1+\sqrt{2}/1152\approx 1.001228$ using a localization method. The lower bound was soon after improved to $1.0075$ by Bezdek~\cite{Bez}.

In $n$-dimensional space, for the standard simplex $\Delta_n=\{\mathbf{x}\in\R^n:x_i\ge0,\ \sum_i x_i\le1\}$, let $\rho_n$ be the infimum of all $r>0$ such that $r\Delta_n+\Lambda=\R^n$ for some lattice $\Lambda$ with $\det(\Lambda)=1$. In their work on the Frobenius problem, Aliev and Gruber~\cite{AG} proved that $\rho_n>(n!)^{1/n}$ for $n\ge2$. Since the lattice covering density is affine invariant, this yields $\theta_L(S_{n})=\rho_n^n/n!>1$.
  
By studying the volumes of generalized difference bodies, Xue and Zong~\cite{XZ} proved in 2018 that
$$\theta_L(S_n)\ge 1+2^{-3n-7}\qquad(n\ge3).$$
In 2023, Fu, Xue and Zong~\cite[Remark~1.1]{FXZ} stated the stronger bound without proof
$$\theta_L(S_n)\ge\frac{n}{n-1+\bigl((n-1)/(2n-1)\bigr)^{n-1}}.$$

Let $\delta_T(S_{n})$ be the supremum of the densities of packings by translates of $S_{n}$. Since $\delta_T(S_n)\le 2^n V(S_n)/V(S_n-S_n)=2^n/\binom{2n}{n}$ (see~\cite{XZ}), Prosanov's inequality~\cite[Theorem~1.2(2)]{Pro} gives, for $n\ge2$,
$$\theta_T(S_n)\ge 1+\bigl(1-\delta_T(S_n)^{1/(n+1)}\bigr)^{n+1}
\ge 1+\left(1-\left(2^n/\binom{2n}{n}\right)^{1/(n+1)}\right)^{n+1}.
$$
All three explicit bounds above tend to $1$ as $n\to\infty$.

With respect to the upper bound of $\theta_T(S_{n})$, it can be deduced from the translative (lattice) covering densities of ordinary convex bodies. For all convex bodies $K$ in $\mathbb{R}^{n}$, Rogers~\cite{Rog} proved that
$$\theta_T(K)\le n\log n+n\log\log n+5n$$ for $n\ge3$.
For lattice coverings, Ordentlich, Regev and Weiss~\cite{Ord21} obtained an upper bound of order $n^2$ in 2022. Li and Liu~\cite{LL} subsequently obtained the bound $n\log n\,(\log\log n)^{10/3+o(1)}$. Recently, OpenAI~\cite{OAI} showed that for every convex body $K$ in dimension $n\ge2$,
\begin{equation}\label{eq:upper}
\theta_L(K)\le Cn\log n
\end{equation}
with an absolute constant $C$.

In this paper, we give a lower bound for $\theta_T(S_{n})$ that tends to infinity with $n$.

\begin{theorem}
For every $n$-simplex $S_{n}$, we have
\begin{equation}\label{eq:lower}
\theta_L(S_n)\ge\theta_T(S_n)\ge(n+1)\left(\frac{n}{n+1}\right)^n>\frac ne.
\end{equation}
\end{theorem}

\begin{remark}
In dimension three, our theorem~\eqref{eq:lower} and the result of $\theta_L(S_{3})$ by Xue~\cite[Theorem~1.2]{X} give
$$\frac{125}{63}=\theta_L(S_3)\ge\theta_T(S_3)\ge\frac{27}{16}=1.6875.$$
The lower bound is better than $1.0075$ by Bezdek~\cite{Bez}.
For simplices, a factor of order $\log n$ remains between the lower bound~\eqref{eq:lower} we obtained and the upper bound~\eqref{eq:upper}.
\end{remark}

\section{Proof of the theorem}\label{sec:proof}

Let $E\subseteq\R^n$ be a bounded and measurable set. We first examine how the translates of $S_{n}$ cover $\mathbf{x}-tS_{n}$ as $\mathbf{x}$ ranges over $E$. Let $M\subseteq\R^n$ be a finite set and suppose that $S_{n}+M$ covers $E-tS_{n}=\{\mathbf{x}-t\mathbf{z}:\mathbf{x}\in E,\,\mathbf{z}\in S_{n}\}$ for some $t>0$. Denote by $N(\mathbf{x})$ the number of translates $S_{n}+\mathbf{q}$ intersecting $\mathbf{x}-tS_{n}$, where $\mathbf{q}\in M$.

For $\mathbf{x}\in E$, the map $\mathbf{y}\mapsto(\mathbf{x}-\mathbf{y})/t$ sends $\mathbf{x}-tS_n$ onto $S_n$ and each $S_n+\mathbf{q}$ onto $(\mathbf{x}-\mathbf{q})/t-S_n/t$. Thus $N(\mathbf{x})$ translates of $-S_n/t$ cover $S_n$. Then we have $N(\mathbf{x})\ge nt$ due to a result of Ambrus~\cite{Am}, who proved that if translates of $-r_1S_{n},\ldots,-r_NS_{n}$ cover $S_{n}$, where $r_j\ge0$, then $\sum_j r_j\ge n$. Here we take $r_j=1/t$ for every $j$. Since $\mathbf{x}-tS_{n}$ intersects $S_{n}+\mathbf{q}$ if and only if $\mathbf{x}\in\mathbf{q}+(1+t)S_{n}$, we have
$$ntV(E)\le\int_E N(\mathbf x)\,d\mathbf x\le\#M\,(1+t)^n V(S_n).$$
In the following lemma, we improve this lower bound on $\#M$ by a factor of $n+1$ at $t=1/n$.

\begin{lemma}
Let $E\subseteq\R^n$ be a bounded and measurable set, and let $M\subseteq\R^n$ be a finite set. If $S_{n}+M$ covers $E-tS_{n}$ for some $t>0$, then
\begin{equation}\label{eq:finite}
\#M\,V(S_n)\ge\frac{(n+1)^2t}{(1+t)^{n+1}}\,V(E).
\end{equation}
\end{lemma}

\begin{proof}
Let $S_n=\operatorname{conv}\{\mathbf v_1,\ldots,\mathbf v_{n+1}\}$. The barycentric coordinates of $\mathbf z\in\R^n$ are the unique scalars $\alpha_i(\mathbf z)$ satisfying
$$\mathbf z=\sum_{i=1}^{n+1}\alpha_i(\mathbf z)\mathbf v_i,\qquad \sum_{i=1}^{n+1}\alpha_i(\mathbf z)=1.$$
Each $\alpha_i$ is affine, and $\mathbf z\in S_n$ if and only if all these coordinates are nonnegative. For $0\le h\le 1$, set
$$D_i(h)=\{\mathbf z\in S_n:\alpha_i(\mathbf z)\le h\}.$$
Let $F_{i}=\{\mathbf{z}\in S_{n}:\alpha_i(\mathbf{z})=0\}$ be the $i$-th facet of $S_{n}$ and $H_{i}$ be the distance from the vertex $\mathbf{v}_{i}$ to the hyperplane containing $F_{i}$. Thus, $D_i(h)$ is a strip along the facet $F_{i}$ of width $hH_{i}$ and relative height $h$.

If $S_{n}$ is covered by finitely many such strips, the sum of their relative heights is at least $1$. Indeed, let $b_i$ be the sum of the relative heights of the strips along $F_i$. If $\sum_i b_i<1$, the point with barycentric coordinates
$$b_i+\frac{1-\sum_j b_j}{n+1},\qquad 1\le i\le n+1,$$
lies in none of the strips, since its $i$-th coordinate exceeds $b_i$ for each $i$.

Fix $\mathbf{x}\in E$. Since $\mathbf{x}-tS_{n}\subseteq S_{n}+M$, the sets
$$P_{\mathbf q}=\{\mathbf z\in S_n:\mathbf x-t\mathbf z\in S_n+\mathbf q\},\qquad \mathbf q\in M,$$
cover $S_{n}$. To enclose each nonempty $P_{\mathbf q}$ in a strip, put
$$f(\mathbf y)=\max\{0,\min_i\alpha_i(\mathbf y)\},\qquad \mathbf q^*=\frac{\mathbf x-\mathbf q}{1+t}.$$
When $P_{\mathbf q}\ne\varnothing$, fix an index $i$ minimizing $\alpha_i(\mathbf{q}^*)$. This choice is independent of $\mathbf{z}\in P_{\mathbf q}$. For every $\mathbf{z}\in P_{\mathbf q}$, we have $\mathbf{w}=\mathbf{x}-t\mathbf{z}-\mathbf{q}\in S_{n}$. Thus $\mathbf{q}^*=(\mathbf{w}+t\mathbf{z})/(1+t)\in S_{n}$, and the affine function $\alpha_i$ satisfies
$$f(\mathbf q^*)=\alpha_i(\mathbf q^*)=\frac{\alpha_i(\mathbf w)+t\alpha_i(\mathbf z)}{1+t}\ge\frac{t}{1+t}\alpha_i(\mathbf z).$$
Since $\alpha_i(\mathbf z)\le1$ on $S_n$, it follows that
$$P_{\mathbf q}\subseteq D_i(h_{\mathbf q}),\qquad h_{\mathbf q}=\min\left\{1,\frac{1+t}{t}f(\mathbf q^*)\right\}.$$
The strips corresponding to the nonempty sets $P_{\mathbf q}$ cover $S_n$. Hence
$$1\le\sum_{\substack{\mathbf q\in M\\P_{\mathbf q}\ne\varnothing}}h_{\mathbf q}\le\frac{1+t}{t}\sum_{\mathbf q\in M}f\left(\frac{\mathbf x-\mathbf q}{1+t}\right),$$
where we used $f\ge0$ for the remaining indices. Thus we obtain
\begin{equation}\label{eq:point}
\sum_{\mathbf q\in M}f\left(\frac{\mathbf x-\mathbf q}{1+t}\right)\ge\frac{t}{1+t}\qquad(\mathbf x\in E).
\end{equation}

Let $\mathbf{c}$ be the centroid of $S_{n}$. The function $f(\mathbf{y})=0$ if $\mathbf{y}\notin S_{n}$ and $f(\mathbf{y})$ has maximum value $1/(n+1)$ at $\mathbf{y}=\mathbf{c}$. For $0<u\le1/(n+1)$, subtracting $u$ from each barycentric coordinate of a point with $f(\mathbf{y})\ge u$ leaves nonnegative coefficients with a total of $1-(n+1)u$. Thus
$$\{\mathbf y:f(\mathbf y)\ge u\}=(n+1)u\,\mathbf c+\bigl(1-(n+1)u\bigr)S_n.$$
Writing $f(\mathbf y)=\int_0^{1/(n+1)}\mathbf 1_{\{0<u\le f(\mathbf y)\}}\,du$ and applying Tonelli's theorem, we obtain
$$\begin{aligned}
\int_{\R^n}f(\mathbf y)\,d\mathbf y
&=\int_0^{1/(n+1)}V\bigl(\{\mathbf y:0<u\le f(\mathbf y)\}\bigr)\,du\\
&=V(S_n)\int_0^{1/(n+1)}\bigl(1-(n+1)u\bigr)^n\,du
=\frac{V(S_n)}{(n+1)^2}.
\end{aligned}$$
Integrating \eqref{eq:point} over $E$ and bounding each integral by its value over $\R^n$ yields
$$\frac{t}{1+t}V(E)\le \sum_{\mathbf q\in M}\int_{\R^n}f\left(\frac{\mathbf x-\mathbf q}{1+t}\right)\,d\mathbf x.$$
With $\mathbf x=\mathbf q+(1+t)\mathbf y$, we obtain
$$\frac{t}{1+t}V(E)\le\#M\,(1+t)^n\int_{\R^n}f(\mathbf y)\,d\mathbf y
=\#M\,(1+t)^n\frac{V(S_n)}{(n+1)^2},$$
which proves \eqref{eq:finite}.
\end{proof}

Now we are ready to prove the main theorem.
\pdfbookmark[2]{Passage to the whole space}{proof.space}

\begin{proof}[Proof of the theorem]
When $t=1/n$, the factor $t/(1+t)^{n+1}$ in \eqref{eq:finite} is maximal, since its derivative is $(1-nt)/(1+t)^{n+2}$. Let $X\subseteq\R^n$ be a locally finite set and $S_{n}+X=\R^n$. There exists an $r>0$ such that
$$-(1+1/n)S_{n}\subseteq W_r.$$
If $S_{n}+\mathbf{q}$ intersects $W_\ell-S_{n}/n$, then
$$\mathbf{q}\in W_\ell-(1+1/n)S_{n}\subseteq W_{\ell+r}.$$
Hence $M=X\cap W_{\ell+r}$ is a finite set and
$$W_\ell-S_{n}/n\subseteq S_{n}+M.$$
Applying the lemma with $E=W_\ell$ and $t=1/n$ gives
$$\#(X\cap W_{\ell+r})\,V(S_n)\ge(n+1)\left(\frac{n}{n+1}\right)^nV(W_\ell).$$
Divide by $V(W_{\ell+r})$ and let $\ell\to\infty$. Since $V(W_\ell)/V(W_{\ell+r})=(\ell/(\ell+r))^n\to1$, this proves the density bound.
\end{proof}

\end{document}